\documentclass[twoside,leqno]{article}
\usepackage{geometry}
\usepackage[utf8]{inputenc}
\usepackage{xcolor,graphicx,hyperref,titling,float}
\usepackage{academicons}
\usepackage{orcidlink}
\usepackage[numbers]{natbib}
\definecolor{orcidlogocol}{HTML}{A6CE39}
\usepackage{titlesec}
\titleformat{\section}
  {\normalfont\fontsize{13}{15}\bfseries}{\thesection}{1em}{}
\usepackage{fancyhdr}
\usepackage{etoolbox}
\newcommand{\inlinemaketitle}{{\let\newpage\relax\maketitle}}

\usepackage{amsmath,amssymb,amsthm,mathtools}
\usepackage{tikz-cd}
\usepackage{enumitem}
\usepackage{microtype}
\usepackage{hyperref}
\usepackage{cleveref}
\usepackage{wrapfig}
\usepackage{orcidlink}

\newtheorem{theorem}{Theorem}[section]
\newtheorem{proposition}[theorem]{Proposition}
\newtheorem{lemma}[theorem]{Lemma}
\newtheorem{corollary}[theorem]{Corollary}
\theoremstyle{definition}
\newtheorem{definition}[theorem]{Definition}

\theoremstyle{remark}
\newtheorem{remark}[theorem]{Remark}

\newcommand{\Z}{\mathbb Z}
\newcommand{\C}{\mathbf C}
\newcommand{\D}{\mathbf D}
\newcommand{\G}{\mathbf G}

\newcommand{\Aut}{\operatorname{Aut}}
\newcommand{\Mor}{\operatorname{Mor}}
\newcommand{\Ob}{\operatorname{Ob}}

\newcommand{\kappaone}{\kappa_1}

\usepackage{ctable} %para mejorar el formato de las tablas

\makeatletter
\newcounter{author}
\renewcommand*\author[1]{%
  \stepcounter{author}%
  \ifnum\c@author=1
    \gdef\@author{#1}%
  \else
    \xdef\@author{\unexpanded\expandafter{\@author\and#1}}%
  \fi
  \csgdef{author@\the\c@author}{#1}}
\newcommand*\email[1]{%
  \csgdef{email@\the\c@author}{#1}}
\newcommand*\address[1]{%
  \csgdef{address@\the\c@author}{#1}}
\AtEndDocument{%
  \xdef\author@count{\the\c@author}%
  \c@author=1
  \print@authors}
\newcommand*\print@authors{%
  \ifnum\c@author>\author@count
  \else
    \print@author{\the\c@author}%
    \advance\c@author by 1
    \expandafter\print@authors
  \fi}
\newcommand*\print@author[1]{%
  \par\medskip
  \begin{tabular}{@{}l@{}}%
    \textsc{Addresses of \csuse{author@#1}}\\
    \csuse{address@#1}\\
    \textit{E-mail address}:
    \href{mailto:\csuse{email@#1}}{\csuse{email@#1}}
  \end{tabular}}
\makeatother

\title{\textbf{A Path-Homotopy Model for the Fundamental Group of a Finite Category}}

\author{Rosero, Pablo\, \orcidlink{0009-0004-5257-883X} }
\address{Universidad Yachay Tech\\ Hacienda San José, 100115\\ Urcuqui, Ecuador}
\email{prosero@yachaytech.edu.ec}

\author{Ajila, Carlos\, \orcidlink{0000-0001-7008-3110} }
\address{Universidad Yachay Tech\\ Hacienda San José, 100115 \\ Urcuqui, Ecuador}
\email{cajila@yachaytech.edu.ec}

\author{Pazmiño, David\, \orcidlink{0000-0003-2100-5110} }
\address{Universitè du Québec a Montréal\\ Laboratoire d'Algèbre, de Combinatoire et d'Informatique Mathématique\\ Montreal, Canadá}
\email{pazmino$\_$pullas.david$\_$emmanuel@courrier.uqam.ca}

\date{November 2026}

  \makeatletter
\newcommand{\showtitle}{\begin{center}{{\bf\Large \@title}}\\
\end{center}}

\newcommand{\showauthor}{{\bf \@author}}
\makeatother

\begin{document}

\inlinemaketitle

\thispagestyle{empty}
 
\begin{abstract}
    We introduce an explicit algebraic model for paths and path homotopies in a finite category by using an infinite zigzag category \(\Lambda\) as a categorical interval. Morphisms of the resulting path groupoid are fixed-endpoint homotopy classes of eventually constant functors \(\Lambda\to\C\). Homotopies fix both tails outside a common finite interval. We prove that concatenation is compatible with path homotopy and that every path class is invertible, so that these classes form a groupoid \(\Pi_{\Lambda}(\C)\). Our main result shows that the canonical functor \(\C\to\Pi_{\Lambda}(\C)\) satisfies the universal property of the groupoid completion. Consequently, \(\Pi_{\Lambda}(\C)\) is naturally equivalent to \(\C\bigl\lbrack\Mor(\C)^{-1}\bigr\rbrack\) and the group of loops based at an object \(A\) is naturally isomorphic to \(\pi_1(B\C,A)\), where \(B\C\) denotes the classifying space of \(\C\). Thus the construction gives a purely algebraic path model for the fundamental group of the classifying space. We also recover the expected groups for the categorical circle and categorical tori.
\end{abstract}



%\newpage

\section{Introduction}

The classifying space $B\C$ of a category $\C$ plays a fundamental role in Quillen's algebraic $K$-theory. In particular, for an exact category $\mathcal E$, Quillen's $Q$-construction defines $K_i(\mathcal E)=\pi_{i+1}(B(Q\mathcal E),0)$ for $i\geq0$ \cite{ref-8}. Since these groups depend only on the homotopy type of $B(Q\mathcal E)$, it is natural to seek algebraic constructions that describe the homotopy invariants of classifying spaces.

The aim of this paper is twofold. First, we introduce a theory of paths and path homotopies for finite categories based on a suitable analogue $\Lambda$ of the unit interval $[0,1]$ in classical homotopy theory. Second, we study the associated fundamental path groupoid $\Pi_\Lambda(\C)$ and its isotropy groups, which we call the fundamental groups $\kappa_1(\C,A)$ of $\C$ at its objects $A$. Our main theorem establishes the universal property of the groupoid completion for $\Pi_\Lambda(\C)$. It follows that this groupoid is naturally equivalent to the fundamental groupoid of the classifying space of $\C$.

The homotopy theory developed here draws on ideas from \cite{ref-4} and has a fundamentally combinatorial character. This perspective facilitates explicit computations and allows us to study the fundamental groups of finite categories directly, without first computing the geometric realization of their nerves. Related path-based constructions are discussed in \cite{ref-3}.

The study of the higher homotopy groups requires substantial additional ideas and techniques, and we therefore leave their investigation for future work.

\section{Categorical paths}\label{sec:paths}

Throughout the paper \(\C\) denotes a finite category. We read categorical composition from right to left, whereas \(\alpha\cdot\beta\) denotes traversal of \(\alpha\) followed by \(\beta\). For path classes we use \(\circ\) for categorical composition.

\subsection{The zigzag interval}

Let \(\preccurlyeq\) be the relation on \(\Z\) given by
\[
m\preccurlyeq n
\quad\Longleftrightarrow\quad
m=n\ \text{ or }\ \bigl(m\text{ is even and }|m-n|=1\bigr).
\]
It is a preorder. We denote by \(\Lambda\) the associated thin category. Omitting identities, its diagram is
\[
\begin{tikzcd}[column sep=2.3em]
\cdots & -2 \arrow[r] \arrow[l] & -1 & 0 \arrow[l] \arrow[r] & 1 & 2 \arrow[l] \arrow[r] & \cdots.
\end{tikzcd}
\]
Thus every nonidentity arrow is of the form \(2r\to 2r-1\) or \(2r\to 2r+1\).

\begin{definition}[Path]\label{def:path}
Let \(A,B\in\Ob(\C)\). A \emph{path from \(A\) to \(B\)} is a functor
\[
\alpha:\Lambda\longrightarrow\C
\]
for which there exist even integers \(m\le n\) such that \(\alpha\) is constant at \(A\) on the left of \(m\) and constant at \(B\) on the right of \(n\). Equivalently,
\[
\alpha(i\to j)=1_A\quad(j\le m),
\qquad
\alpha(i\to j)=1_B\quad(j\ge n).
\]
We call \(m\) a lower bound and \(n\) an upper bound. We write \(\Phi_{\C}(A,B)\) for the set of such paths.
\end{definition}

A path from \(A\) to itself is a \emph{loop based at \(A\)}. The constant path at \(A\) is denoted by \(\widehat A\). We call \(\C\) path connected if any two objects are joined by a path.

For a nonconstant path, let \(\min\alpha\) and \(\max\alpha\) denote respectively the greatest even lower bound and least even upper bound. Only the finite portion between these integers contains nonconstant data. If \(m=\min\alpha\) and \(n=\max\alpha\), then this portion has the form
\[
\alpha(m)\xrightarrow{u_m}\alpha(m+1)
\xleftarrow{v_m}\alpha(m+2)
\xrightarrow{u_{m+2}}\cdots
\xleftarrow{v_{n-2}}\alpha(n).
\]

For a constant path $\widehat{A}$, we adopt the convention
\[
\min \widehat{A} := 0,
\qquad
\max \widehat{A} := 0.
\]
These are bookkeeping values: a constant path still admits any even integer as a lower or upper bound.

\begin{definition}[Reverse path]
If \(\alpha:\Lambda\to\C\) is a path, define \(\overline\alpha:\Lambda\to\C\) by
\[
\overline\alpha(k)=\alpha(-k),
\qquad
\overline\alpha(i\to j)=\alpha(-i\to -j).
\]
Then \(\overline\alpha\) is a path with the opposite endpoints.
\end{definition}

\begin{definition}[Induced path]\label{def:induced-path}
Given \(f:A\to B\) and an even integer \(2r\), let \(f^{(2r)}\) be the path with objects \(A\) at indices \(k\leq2r\), objects \(B\) at indices \(k\geq2r+1\), the arrow \(f\) in the position \(2r\to2r+1\), and identities on all other arrows. Its relevant finite part is represented by
\[
\begin{tikzcd}
A \arrow{r}{f} & B & B \arrow{l}{1_B}.
\end{tikzcd}
\]
If \(f\) is an identity, this is a constant path.
\end{definition}

\begin{definition}[Translation]
If \(\alpha:\Lambda\to\C\) is a path, for \(2r\in2\Z\), define the translate path \(\alpha[2r]\) by
\[
\alpha[2r](k)=\alpha(k+2r),
\]
\[
\alpha[2r](i\to j)=\alpha(i+2r\to j+2r).
\]
\end{definition}

\subsection{Concatenation}

\begin{definition}[Concatenation]\label{def:concat}
Let \(\alpha\in\Phi_{\C}(A,B)\) and \(\beta\in\Phi_{\C}(B,C)\), and write
\[
(m,n,p,q)=(\min\alpha,\max\alpha,\min\beta,\max\beta).
\]
Their concatenation \(\alpha\cdot\beta\in\Phi_{\C}(A,C)\) is the path defined by
\[
(\alpha\cdot\beta)(k)=
\begin{cases}
\alpha(k),&k\le n,\\
\beta(k+p-n),&k\ge n,
\end{cases}
\]
and analogously on arrows:
\[
(\alpha\cdot\beta)(i\to j)=
\begin{cases}
\alpha(i\to j),&j\le n,\\
\beta(i+p-n\to j+p-n),&j\ge n.
\end{cases}
\]
\end{definition}

\begin{proposition}\label{prop:concat-assoc}
Concatenation is strictly associative whenever defined:
\[
(\alpha\cdot\beta)\cdot\gamma
=
\alpha\cdot(\beta\cdot\gamma).
\]
\end{proposition}
\begin{proof}
If all three paths are nonconstant, both sides place their finite nontrivial parts consecutively. More explicitly, if their bounds are \((m,n),(p,q),(r,s)\), both sides have object formula
\[
\begin{cases}
\alpha(k),&k\leq n,\\
\beta(k+p-n),&n\leq k\leq n+q-p,\\
\gamma(k+r-n-q+p),&k\geq n+q-p,
\end{cases}
\]
and the corresponding formula on arrows. For constant factors the definition gives the exact equalities
\[
\alpha\cdot\widehat B=\alpha,
\qquad
\widehat A\cdot\alpha=\alpha[\min\alpha].
\]
The latter normalizes the initial bound to zero, and doing this twice has the same effect as doing it once. Substitution of these equalities proves associativity in the remaining cases.
\end{proof}

\section{Path homotopy}\label{sec:homotopy}

We define path homotopy directly, without first introducing a separate global theory of homotopy between arbitrary functors.

\begin{definition}[Path homotopy]\label{def:path-homotopy}
Let \(\alpha,\beta\in\Phi_{\C}(A,B)\). A \emph{path homotopy} from \(\alpha\) to \(\beta\) is a functor
\[
H:\Lambda\times\Lambda\longrightarrow\C
\]
for which there exist even integers \(r\le s\) and \(M\leq N\) such that
\[
H(-,k)=\alpha\quad(k\le r),
\qquad
H(-,k)=\beta\quad(k\ge s),
\]
and, moreover,
\[
H(k,-)=\widehat A\quad(k\leq M),
\qquad
H(k,-)=\widehat B\quad(k\geq N).
\]
All these equalities are equalities of functors, including their action on arrows. We write \(\alpha\sim\beta\).
\end{definition}

The horizontal bounds \(M,N\) are common bounds for the entire homotopy. They need not be extremal bounds for either endpoint path and may be enlarged outward when gluing homotopies.

\begin{proposition}\label{prop:homotopy-equivalence}
For fixed endpoints \(A,B\), path homotopy is an equivalence relation on \(\Phi_{\C}(A,B)\).
\end{proposition}
\begin{proof}
Reflexivity is given by the constant homotopy. Symmetry follows by precomposing the second \(\Lambda\)-coordinate with \(k\mapsto-k\).

For transitivity, let \(H:\alpha\sim\beta\) and \(K:\beta\sim\gamma\) have time bounds \((r,s)\), \((r',s')\) and horizontal bounds \((M,N)\), \((M',N')\). Set
\[
L(i,k)=\begin{cases}
H(i,k+s),&k\leq0,\\
K(i,k+r'),&k\geq0.
\end{cases}
\]
On arrows use the first prescription when the target time index is at most zero and the second when it is at least zero. They agree on the slice at zero, namely \(\beta\), including all its arrows. Since zero is even, every time arrow lies on one side of the cut or meets it. Thus \(L\) is a functor. It has time bounds \(r-s,s'-r'\) and fixed-tail bounds
\[
\min\{M,M'\},\qquad\max\{N,N'\}.
\]
It is therefore a path homotopy from \(\alpha\) to \(\gamma\).
\end{proof}

\subsection{Insertion of identities and translation}

For later use, we introduce an elementary operation that inserts a pair of identity arrows into a path. For each $r\in\mathbb Z$, define a functor $\rho_r\colon\Lambda\to\Lambda$ on objects by
\[
\rho_r(k)=
\begin{cases}
k+2, & k\leq r-2,\\
r,   & k=r-1,\\
k,   & k\geq r.
\end{cases}
\]
On morphisms, $\rho_r$ sends $i\to j$ to $\rho_r(i)\to\rho_r(j)$, interpreted as an identity when $\rho_r(i)=\rho_r(j)$. This is well defined: every nonidentity arrow of $\Lambda$ is sent either to an identity or to an arrow of $\Lambda$.

Given a path $\alpha\colon\Lambda\to\mathbf C$, set
\[
\Gamma_r\alpha:=\alpha\circ\rho_r.
\]
Explicitly,
\[
(\Gamma_r\alpha)(k)=
\begin{cases}
\alpha(k+2), & k\leq r-2,\\
\alpha(r),  & k=r-1,\\
\alpha(k),  & k\geq r,
\end{cases}
\]
and
\[
(\Gamma_r\alpha)(i\to j)
=
\alpha\bigl(\rho_r(i)\to\rho_r(j)\bigr).
\]
Thus $\Gamma_r\alpha$ is a path with the same endpoints as $\alpha$. The insertion is made immediately to the left of $\alpha(r)$, shifting the preceding data two positions to the left. The inserted arrows are identities and have the form $\to\!\cdot\!\leftarrow$ or $\leftarrow\!\cdot\!\to$, according to the parity of $r$.

If $\alpha$ is nonconstant, then
\[
\Gamma_r\alpha=\alpha
\qquad\text{whenever }r\leq\min\alpha.
\]
If $\alpha$ is constant, this equality holds for every $r$.

\begin{lemma}\label{lem:gamma}
For every path $\alpha$ and every $r\in\mathbb Z$,
\[
\Gamma_r\alpha\sim\Gamma_{r+1}\alpha.
\]
Consequently, $\alpha\sim\Gamma_r\alpha$ for every $r$.
\end{lemma}
\begin{proof}
Set $P=\Gamma_r\alpha$ and $Q=\Gamma_{r+1}\alpha$. Their object assignments agree outside $r-1,r$, where
\[
P(r-1)=P(r)=\alpha(r),
\qquad
Q(r-1)=Q(r)=\alpha(r+1).
\]
If $r$ is even, put $\varphi=\alpha(r\to r+1)$. There is a natural transformation $\eta\colon P\Rightarrow Q$ with components
\[
\eta_i=
\begin{cases}
\varphi, & i=r-1,r,\\
1_{P(i)}, & \text{otherwise}.
\end{cases}
\]
If $r$ is odd, the same prescription, with $\varphi=\alpha(r+1\to r)$, defines a natural transformation $\eta\colon Q\Rightarrow P$. Naturality follows from the insertion formulas: the affected squares involve only $\varphi$ and identities.

Write $\eta\colon U\Rightarrow V$ for the transformation in the appropriate direction. It determines a functor $\mathcal H\colon\Lambda\times\Lambda\to\mathbf C$ with
\[
\mathcal H(-,k)=
\begin{cases}
U, & k\leq0,\\
V, & k\geq1,
\end{cases}
\]
whose components on $0\to1$ are $\eta$, with identity components on every other time arrow. Take even time bounds $0,2$. Choose an even lower bound $M$ for both paths with $M<r-1$ and an even upper bound $N$ with $N>r$. On these tails the paths are constant and all components of $\eta$ are identities. Thus $\mathcal H$ is a path homotopy. Symmetry gives $P\sim Q$ in either parity.

Finally, if $\alpha$ is nonconstant, choose $p\leq\min\{r,\min\alpha\}$. Then $\Gamma_p\alpha=\alpha$, and successive applications of the first assertion give $\alpha\sim\Gamma_r\alpha$. The constant case is immediate.
\end{proof}

\begin{corollary}[Translation invariance]\label{cor:translation}
For every path \(\alpha\) and every \(2r\in2\Z\),
\[
\alpha\sim\alpha[2r].
\]
\end{corollary}
\begin{proof}
If $\alpha$ is nonconstant, put $m=\min\alpha$ and $n=\max\alpha$. The insertion formulas give $\Gamma_m\alpha=\alpha$ and $\Gamma_n\alpha=\alpha[2]$. Apply \Cref{lem:gamma} between these positions. Iteration proves the result for positive even translations; applying the same argument to $\alpha[-2]$ and using symmetry gives negative translations as well. Constant paths are unchanged.
\end{proof}

\begin{lemma}[Choice of concatenation bounds]\label{lem:cuts}
If concatenation is performed using any even upper bound $a$ for $\alpha$ and any even lower bound $b$ for $\beta$, the resulting path is homotopic to $\alpha\cdot\beta$.
\end{lemma}
\begin{proof}
For nonconstant factors, changing the cuts from $\max\alpha,\min\beta$ to $a,b$ inserts
\[
\frac{a-\max\alpha+\min\beta-b}{2}
\]
pairs of identities at the common endpoint. Each insertion preserves homotopy by \Cref{lem:gamma,cor:translation}: an insertion shifting the suffix to the right is the translate by $-2$ of a $\Gamma$ insertion. If a factor is constant, changing cuts only translates the other factor, or leaves it unchanged. If both are constant, the assertion is immediate.
\end{proof}

\subsection{Compatibility with concatenation and reversal}

\begin{proposition}\label{prop:concat-homotopy}
If \(\alpha\sim\alpha'\) in \(\Phi_{\C}(A,B)\) and \(\beta\sim\beta'\) in \(\Phi_{\C}(B,C)\), then
\[
\alpha\cdot\beta\sim\alpha'\cdot\beta'.
\]
\end{proposition}
\begin{proof}
Let $H:\alpha\sim\alpha'$ and $K:\beta\sim\beta'$. Choose an even cut $a$ in the fixed right tail of $H$ and an even cut $b$ in the fixed left tail of $K$. Define
\[
L(i,k)=\begin{cases}
H(i,k),&i\leq a,\\
K(i+b-a,k),&i\geq a.
\end{cases}
\]
On arrows use the corresponding prescriptions according to whether the target horizontal index is at most or at least $a$. Both agree at the cut as constant functors at $B$, including the vertical identity arrows. Hence this defines a functor. The minimum of the initial time bounds and maximum of the final time bounds give time bounds for $L$. Its fixed tails follow from those of $H,K$. Thus $L$ connects concatenations made at $a,b$. By \Cref{lem:cuts}, these are homotopic to the prescribed concatenations.
\end{proof}

\begin{proposition}[Units]\label{prop:units}
For \(\alpha\in\Phi_{\C}(A,B)\),
\[
\widehat A\cdot\alpha\sim\alpha,
\qquad
\alpha\cdot\widehat B=\alpha.
\]
\end{proposition}
\begin{proof}
The first concatenation is $\alpha[\min\alpha]$, and the second agrees exactly with $\alpha$. Apply \Cref{cor:translation}.
\end{proof}

\begin{lemma}[Reversal]\label{lem:reversal}
If $\alpha\sim\beta$, then $\overline\alpha\sim\overline\beta$. Moreover, for composable paths,
\[
\overline{\alpha\cdot\beta}\sim
\overline\beta\cdot\overline\alpha.
\]
\end{lemma}
\begin{proof}
For the first assertion reflect the first coordinate of a path homotopy. For the second, reflection reverses the order of the two finite pieces. Their placement differs from the prescribed reverse concatenation by an even translation and, if necessary, a change of admissible cuts. Apply \Cref{cor:translation,lem:cuts}.
\end{proof}

\begin{lemma}[Elementary decomposition]\label{lem:decomposition}
Let \(\alpha\in\Phi_{\C}(A,B)\), with finite zigzag between even bounds
\[
A=X_0\xrightarrow{u_0}X_1\xleftarrow{v_0}X_2
\xrightarrow{u_1}\cdots
\xleftarrow{v_{r-1}}X_{2r}=B.
\]
Then
\[
\alpha\sim u_0^{(0)}\cdot\overline{v_0^{(0)}}\cdot\ldots\cdot
u_{r-1}^{(0)}\cdot\overline{v_{r-1}^{(0)}}.
\]
\end{lemma}
\begin{proof}
Concatenate the induced paths for the displayed arrows, using the reverse induced path whenever the zigzag is traversed against the direction of the corresponding morphism. One may use the displayed two-step bounds even for identity arrows by \Cref{lem:cuts}. The resulting path has the same data as $\alpha$, separated by an extra pair of identities at each odd-indexed object and shifted by an even translation. These differences are removed by \Cref{lem:gamma,cor:translation}.
\end{proof}

\begin{lemma}[Elementary cancellation]\label{lem:elementary-cancel}
For every morphism \(f:A\to B\),
\[
f^{(0)}\cdot\overline{f^{(0)}}\sim\widehat A,
\qquad
\overline{f^{(0)}}\cdot f^{(0)}\sim\widehat B.
\]
\end{lemma}
\begin{proof}
If $f$ is an identity, both relations are immediate.
Otherwise, we prove the first relation; the second is analogous.
All unlabeled arrows in the following commutative diagram
are identities:
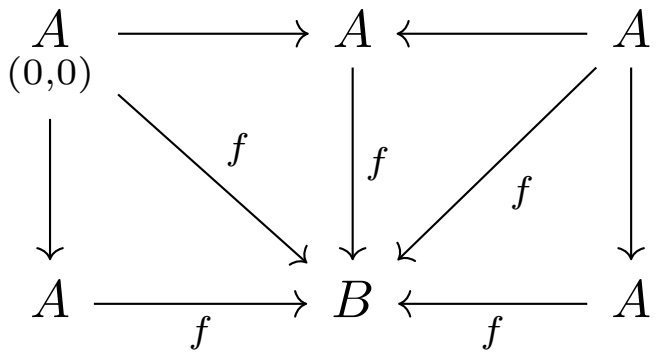
\[
\begin{tikzcd}[column sep=large, row sep=large]
\underset{(0,0)}{A}
    \arrow[r]
    \arrow[d]
    \arrow[rd,"f"]
&
A \arrow[d,"f"]
&
A \arrow[l]
    \arrow[d]
    \arrow[ld,"f"]
\\
A \arrow[r,"f"']
&
B
&
A \arrow[l,"f"]
\end{tikzcd}
\]
Extend the diagram by constant tails and identity vertical
maps. Its diagonal arrows agree with both corresponding
composites, so it defines a functor
$\mathcal H\colon\Lambda\times\Lambda\to\C$.
Take the top row for all time indices $k\leq0$
and the bottom row for all $k\geq1$.
With even time bounds $0,2$ and horizontal bounds $0,2$,
this gives a path homotopy from $\widehat A$ to the path
\[
\delta:\qquad A\xrightarrow{f}B\xleftarrow{f}A,
\]
placed at positions $0,1,2$.

The concatenation
$f^{(0)}\cdot\overline{f^{(0)}}$ is obtained from
$\delta$ by inserting a pair of identity arrows at $B$.
More precisely,
\[
f^{(0)}\cdot\overline{f^{(0)}}=(\Gamma_1\delta)[-2].
\]
Hence, by \Cref{lem:gamma,cor:translation} and symmetry,
\[
f^{(0)}\cdot\overline{f^{(0)}}\sim\delta\sim\widehat A.
\]
\end{proof}

\begin{proposition}[Cancellation]\label{prop:cancellation}
For every path \(\alpha\in\Phi_{\C}(A,B)\),
\[
\alpha\cdot\overline\alpha\sim\widehat A,
\qquad
\overline\alpha\cdot\alpha\sim\widehat B.
\]
\end{proposition}
\begin{proof}
Write $\alpha$ as a concatenation of induced paths and their reverses up to homotopy by \Cref{lem:decomposition}. By \Cref{lem:reversal}, its reverse is the reversed list of reverse factors, up to homotopy. In $\alpha\cdot\overline\alpha$ the final elementary factor is adjacent to its reverse and cancels by \Cref{lem:elementary-cancel}. Compatibility with concatenation and the unit relations allow this cancellation to be repeated until only the constant path remains. Apply this assertion to $\overline\alpha$ for the second relation.
\end{proof}

\section{The fundamental path groupoid}\label{sec:groupoid}

\begin{definition}\label{def:path-groupoid}
Define \(\Pi_{\Lambda}(\C)\) by
\[
\Ob\Pi_{\Lambda}(\C)=\Ob\C,
\qquad
\Pi_{\Lambda}(\C)(A,B)=\Phi_{\C}(A,B)/{\sim}.
\]
For classes represented by composable paths, set
\[
[\beta]\circ[\alpha]:=[\alpha\cdot\beta].
\]
\end{definition}

\begin{proposition}\label{prop:path-groupoid}
The category \(\Pi_{\Lambda}(\C)\) is a groupoid. Its identity at \(A\) is \([\widehat A]\), and
\[
[\alpha]^{-1}=[\overline\alpha].
\]
\end{proposition}
\begin{proof}
The composition is well defined by \Cref{prop:concat-homotopy}, associative by \Cref{prop:concat-assoc}, and has identities by \Cref{prop:units}. The inverse formula follows from \Cref{prop:cancellation}.
\end{proof}

\subsection{The canonical functor}

For a morphism \(f:A\to B\), set
\[
J_{\C}(f):=[f^{(0)}],
\qquad
J_{\C}(A)=A.
\]

\begin{lemma}\label{lem:J-functor}
The assignment \(J_{\C}:\C\to\Pi_{\Lambda}(\C)\) is a functor.
\end{lemma}
\begin{proof}
The induced path of \(1_A\) equals \(\widehat A\), so identities are preserved. Let \(A\xrightarrow{f}B\xrightarrow{g}C\). The concatenation, using two-step bounds, has finite diagram
\[
A\xrightarrow{f}B\xleftarrow{1_B}B\xrightarrow{g}C\xleftarrow{1_C}C.
\]
It is homotopic to the prescribed concatenation by \Cref{lem:cuts}, including when one of the arrows is an identity. A natural transformation with vertical maps \(1_A,g,g,1_C,1_C\) connects it to \((g\circ f)^{(0)}\), with identity maps on the tails. This gives a path homotopy, hence
\[
J_{\C}(g)\circ J_{\C}(f)=J_{\C}(g\circ f).
\]
\end{proof}

\subsection{Universal property}

Let \(F:\C\to\G\) be a functor to a groupoid. For a path \(\alpha\) with finite zigzag
\[
A=X_0\xrightarrow{u_0}X_1\xleftarrow{v_0}X_2
\xrightarrow{u_1}\cdots
\xleftarrow{v_{r-1}}X_{2r}=B,
\]
define its \emph{evaluation under \(F\)} by
\begin{equation}\label{eq:evaluation}
E_F(\alpha)
=
F(v_{r-1})^{-1}F(u_{r-1})\cdots
F(v_0)^{-1}F(u_0).
\end{equation}
This is a morphism from $F(A)$ to $F(B)$, with products read as categorical compositions. For a constant path, set \(E_F(\widehat A)=1_{F(A)}\). Enlarging the finite interval adds only identity factors, so the evaluation does not depend on the chosen even bounds.

\begin{lemma}\label{lem:evaluation-homotopy}
If \(\alpha\sim\beta\), then
\[
E_F(\alpha)=E_F(\beta).
\]
\end{lemma}
\begin{proof}
Let $H:\Lambda\times\Lambda\to\C$ be a path homotopy
from $\alpha$ to $\beta$, with even time bounds $t_0\leq t_1$
and common even horizontal bounds $M\leq N$.
If $M=N$, enlarge the horizontal bounds outward.
Write $N-M=2r$.

Two adjacent time slices of $H$ are connected by a natural
transformation, in one direction or the other according to
the orientation of the corresponding arrow of $\Lambda$.
After applying $F$, every component is invertible because
$\G$ is a groupoid.

Let $R,S:\Lambda\to\C$ be such adjacent slices, and put
$P=F\circ R$, $Q=F\circ S$. Suppose first that the induced
natural transformation is directed from $P$ to $Q$.
Reindex the horizontal positions $M,M+1,\ldots,N$ as
$0,1,\ldots,2r$.
The slices and transformation can be depicted as follows:
\[
\begin{tikzcd}[column sep=small]
P_0\arrow[r,"p_0"]\arrow[d,"a_0"]
& P_1\arrow[d,"b_0"]
& P_2\arrow[l,"p_0'"']\arrow[r,"p_1"]\arrow[d,"a_1"]
& \cdots
& P_{2r}\arrow[l,"p_{r-1}'"']\arrow[d,"a_r"]
\\
Q_0\arrow[r,"q_0"]
& Q_1
& Q_2\arrow[l,"q_0'"']\arrow[r,"q_1"]
& \cdots
& Q_{2r}\arrow[l,"q_{r-1}'"']
\end{tikzcd}
\]
Here all the displayed objects and arrows already belong
to $\G$. Naturality gives
\[
q_i=b_i p_i a_i^{-1},\qquad
q_i'=b_i p_i'a_{i+1}^{-1}.
\]
Therefore
\[
(q_i')^{-1}q_i
=a_{i+1}(p_i')^{-1}p_i a_i^{-1}.
\]
Multiplying these identities in the order of evaluation,
the intermediate factors $a_i^{-1}a_i$ cancel, giving
\begin{align*}
&(q_{r-1}')^{-1}q_{r-1}\cdots(q_0')^{-1}q_0\\
&\quad=a_r\bigl((p_{r-1}')^{-1}p_{r-1}\cdots
(p_0')^{-1}p_0\bigr)a_0^{-1}.
\end{align*}
Since the endpoints lie on the fixed tails,
\[
P_0=Q_0=F(A),\qquad P_{2r}=Q_{2r}=F(B),
\]
and the corresponding components are
\[
a_0=1_{F(A)},\qquad a_r=1_{F(B)}.
\]
Thus $E_F(R)=E_F(S)$. If the natural transformation is
reversed, interchange $R$ and $S$ to obtain the same equality.

There are only finitely many adjacent time slices between
$t_0$ and $t_1$. Iterating the preceding equality over these
slices gives $E_F(\alpha)=E_F(\beta)$.
\end{proof}

\begin{theorem}[Universal property]\label{thm:universal}
Let \(\C\) be a finite category. For every groupoid \(\G\) and every functor \(F:\C\to\G\), there exists a unique functor
\[
\widetilde F:\Pi_{\Lambda}(\C)\longrightarrow\G
\]
such that
\[
\widetilde F\circ J_{\C}=F.
\]
\end{theorem}
\begin{proof}
Define \(\widetilde F\) on objects by \(\widetilde F(A)=F(A)\) and on morphisms by
\[
\widetilde F([\alpha])=E_F(\alpha).
\]
This is well defined by \Cref{lem:evaluation-homotopy}. Evaluation of a concatenation is the composite of the evaluations, and constant paths evaluate to identities, so \(\widetilde F\) is a functor. By construction, $\widetilde F([f^{(0)}])=F(f)$, therefore \(\widetilde FJ_{\C}=F\).

For uniqueness, let \(K\) satisfy \(KJ_{\C}=F\). By \Cref{lem:decomposition}, every morphism \([\alpha]\) is a composite of morphisms \(J_{\C}(f)\) and their inverses. Functoriality therefore forces $K([\alpha])=E_F(\alpha)=\widetilde F([\alpha])$. Thus \(K=\widetilde F\).
\end{proof}

\begin{corollary}[Groupoid completion]\label{cor:groupoid-completion}
The functor \(J_{\C}\) exhibits \(\Pi_{\Lambda}(\C)\) as the groupoid completion of \(\C\). In particular, there is a canonical isomorphism under $\C$,
\[
\Pi_{\Lambda}(\C)\cong \C[\Mor(\C)^{-1}].
\]
\end{corollary}
\begin{proof}
This is the universal property of localization at all morphisms. The two comparison functors are inverse by uniqueness.
\end{proof}

\begin{remark}
The conclusion of \Cref{cor:groupoid-completion} is closely related to the path-based universal-groupoid construction of \cite{ref-3}. The point of the present model is the explicit use of the eventually constant zigzag interval \(\Lambda\), which makes path representatives, concatenation, and fixed-endpoint homotopies concrete for finite categories.
\end{remark}

\subsection{Functoriality}

\begin{proposition}\label{prop:Pi-functorial}
A functor \(F:\C\to\D\) induces a functor
\[
\Pi_{\Lambda}(F):\Pi_{\Lambda}(\C)\longrightarrow\Pi_{\Lambda}(\D),
\qquad
[\alpha]\longmapsto[F\circ\alpha].
\]
Thus \(\Pi_{\Lambda}\) defines a functor from finite categories to groupoids.
\end{proposition}
\begin{proof}
Postcomposition sends paths to paths and homotopies to homotopies with the same common bounds. It therefore gives a well-defined map on classes. A functor may send nonidentity arrows to identities, so extremal bounds need not be preserved. However, the original concatenation bounds remain admissible for the image paths, and postcomposition commutes with gluing at these bounds. By \Cref{lem:cuts}, this gluing is homotopic to the prescribed image concatenation. Identities are preserved because constant paths are preserved. Identity functors and composition of functors are preserved directly.
\end{proof}

\section{The fundamental group}\label{sec:fundamental}

\begin{definition}\label{def:kappa}
For \(A\in\Ob(\C)\), define
\[
\kappaone(\C,A)
:=
\Aut_{\Pi_{\Lambda}(\C)}(A).
\]
Equivalently, this is the set of path-homotopy classes of loops based at \(A\), with multiplication given by categorical composition:
\[
[\beta]\circ[\alpha]=[\alpha\cdot\beta].
\]
\end{definition}

The group structure is immediate from \Cref{prop:path-groupoid}. Products written by juxtaposition are read from right to left, as in \eqref{eq:evaluation}.

\subsection{Change of base object}

\begin{proposition}\label{prop:base-change}
Let \(\alpha\) be a path from \(A\) to \(B\). Then
\[
\Upsilon_{\alpha}:\kappaone(\C,A)\longrightarrow\kappaone(\C,B),
\qquad
[\gamma]\longmapsto[\alpha]\circ[\gamma]\circ[\overline\alpha]
\]
is a group isomorphism. Its inverse is \(\Upsilon_{\overline\alpha}\). Moreover, \(\Upsilon_{\alpha}\) depends only on the path-homotopy class of \(\alpha\), and if \(\beta\) is a path from \(B\) to \(C\), then
\[
\Upsilon_{\alpha\cdot\beta}
=
\Upsilon_{\beta}\circ\Upsilon_{\alpha}.
\]
\end{proposition}
\begin{proof}
In the groupoid \(\Pi_{\Lambda}(\C)\), the class \([\alpha]:A\to B\) is an isomorphism. The displayed map is conjugation by this isomorphism. In terms of traversal it is represented by $\overline\alpha\cdot\gamma\cdot\alpha$, a loop at $B$. All assertions follow from associativity and inversion in the groupoid.
\end{proof}

\begin{corollary}
If \(\C\) is path connected, then \(\kappaone(\C,A)\cong\kappaone(\C,B)\) for all objects \(A,B\).
\end{corollary}
We may write $\kappaone(\C)$ for this isomorphism type, without asserting a canonical change of base object in the absence of a chosen path.

\subsection{Comparison with the classifying space}

Let \(B\C=|N\C|\) denote the classifying space of \(\C\). A classical theorem identifies the fundamental groupoid on its vertices with the groupoid completion of \(\C\); see \cite{ref-1} and \cite{ref-7}.

\begin{theorem}\label{thm:comparison}
For every finite category \(\C\), there is a natural equivalence of groupoids
\[
\Pi_{\Lambda}(\C)\simeq\Pi_1(B\C).
\]
More precisely, $\Pi_{\Lambda}(\C)$ is naturally isomorphic to the full subgroupoid on the vertices corresponding to $\Ob\C$. Consequently, for every object \(A\in\C\),
\[
\boxed{\ \kappaone(\C,A)\cong\pi_1(B\C,A).\ }
\]
\end{theorem}
\begin{proof}
The edge-path presentation of the nerve has one generator for each morphism, its formal inverse, and the relations imposed by $2$-simplices. The latter are exactly the composition relations $[g]\circ[f]=[gf]$, together with identity relations from degenerate edges. Thus the fundamental groupoid on vertices is the localization at all morphisms. Combine this with \Cref{cor:groupoid-completion}. The construction is natural because functors preserve edges and simplices. Every point of the realization is joined within a simplex to a vertex, so the full subgroupoid on vertices is equivalent to the entire fundamental groupoid. Taking automorphism groups at $A$ gives the asserted isomorphism.
\end{proof}

\subsection{Maps induced by functors}

If \(F:(\C,A)\to(\D,B)\) is a pointed functor, \Cref{prop:Pi-functorial} induces
\[
F_*:\kappaone(\C,A)\longrightarrow\kappaone(\D,B),
\qquad
[\gamma]\longmapsto[F\circ\gamma].
\]
It is a group homomorphism, and
\[
(G\circ F)_*=G_*\circ F_*,
\qquad
(1_{(\C,A)})_*=1_{\kappaone(\C,A)}.
\]

\begin{proposition}\label{prop:naturality-base-change}
Let \(F:\C\to\D\) be a functor and let \(\alpha\) be a path in \(\C\) from \(A\) to \(B\). Then
\[
\begin{tikzcd}[row sep=3.5em,column sep=4em]
\kappaone(\C,A)
    \arrow{r}{F_*}
    \arrow{d}[swap]{\Upsilon_{\alpha}}
&
\kappaone(\D,F(A))
    \arrow{d}{\Upsilon_{F\circ\alpha}}
\\
\kappaone(\C,B)
    \arrow{r}[swap]{F_*}
&
\kappaone(\D,F(B))
\end{tikzcd}
\]
commutes.
\end{proposition}
\begin{proof}
Both routes send \([\gamma]\) to
\[
[F\circ\alpha]\circ[F\circ\gamma]\circ[\overline{F\circ\alpha}].
\]
\end{proof}

\subsection{Products}

\begin{proposition}\label{prop:products}
For pointed finite categories \((\C_i,A_i)\), \(1\le i\le n\),
\[
\kappaone\!\left(\prod_{i=1}^n\C_i,(A_1,\ldots,A_n)\right)
\cong
\prod_{i=1}^n\kappaone(\C_i,A_i).
\]
\end{proposition}
\begin{proof}
A path in a product category is exactly a tuple of paths in the factors. For the converse, finitely many component paths have common bounds obtained by taking the minimum of their lower bounds and the maximum of their upper bounds. Likewise a tuple of homotopies defines a homotopy in the product by taking minima and maxima of their time and horizontal bounds. Thus product paths are homotopic exactly when their components are.

The projections therefore induce bijections on morphism sets between the path groupoid of the product and the product of the path groupoids. They preserve composition by \Cref{prop:Pi-functorial}, so this is an isomorphism of groupoids. Taking automorphism groups at \((A_1,\ldots,A_n)\) gives the result.
\end{proof}

\section{Examples}\label{sec:examples}

\subsection{The categorical circle}

Let \(\mathbf S^1\) be the category with two objects \(A,B\) and two distinct parallel nonidentity arrows
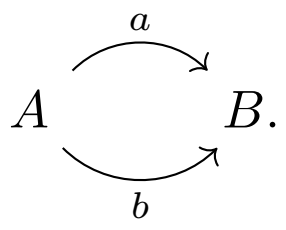
\[
\begin{tikzcd}
A
\arrow[bend left=45]{r}{a}
\arrow[bend right=45]{r}[swap]{b}
&
B.
\end{tikzcd}
\]
Its groupoid completion is generated by \(a,b:A\to B\), with both arrows invertible and no relation between them beyond the groupoid axioms. At the object \(A\), every loop is represented by a power of \(b^{-1}a\): after adjacent inverse pairs are removed, a nonempty loop must alternate $a$ with $b^{-1}$, or $b$ with $a^{-1}$.

These powers are distinct. Indeed, the functor to the one-object groupoid $\Z$ that sends $a$ to $1$ and $b$ to $0$ extends by \Cref{thm:universal}; it sends $(b^{-1}a)^k$ to $k$. Therefore
\[
\kappaone(\mathbf S^1,A)
\cong
\langle b^{-1}a\rangle
\cong\Z.
\]
Since \(\mathbf S^1\) is path connected, the same holds at \(B\); thus
\[
\kappaone(\mathbf S^1)\cong\Z.
\]
By \Cref{thm:comparison}, this agrees with \(\pi_1(B\mathbf S^1)\cong\Z\).

\subsection{Categorical tori}

Define
\[
\mathbf T^n=(\mathbf S^1)^n.
\]
By \Cref{prop:products},
\[
\kappaone(\mathbf T^n)
\cong
\kappaone(\mathbf S^1)^n
\cong
\Z^n.
\]
Again this agrees with the classical fundamental group of the \(n\)-torus. The nerve preserves products, and geometric realization preserves finite products in the usual compactly generated setting.

\subsection{A contractible example}

If \(\mathbf D\) is a finite category whose classifying space is contractible, then \Cref{thm:comparison} gives
\[
\kappaone(\mathbf D,A)=\{1\}
\]
for every object \(A\). In particular this holds for a category with an initial or terminal object.

\subsection{Groups as categories}

Let $G$ be a finite group, considered as a category with a
single object $\star$. Every object of a path
$\alpha:\Lambda\to G$ is $\star$, so the path is determined
by its arrow labels, all but finitely many of which are the
identity element of $G$.

After an even translation and a choice of sufficiently wide
even bounds, write the relevant finite portion as
\[
\star\xrightarrow{g_0}\star\xleftarrow{g_1}\star
\xrightarrow{g_2}\cdots
\xrightarrow{g_{2r}}\star\xleftarrow{1}\star.
\]
Here the first object is at position $0$, and all arrows on
the omitted tails are identities. The final identity arrow
ensures that the chosen upper bound is even.

\begin{figure}[h]
    \centering
    \[
\begin{tikzcd}[row sep=large, column sep=large]
    {\star}\arrow[r] & {\star} & {\star}\arrow[l,description]\\
    {\star}\arrow[r,description,"{g_{2r}}"]\arrow[u,description,"{g_{2r}}"]\arrow[d,swap,"{g_{2r-1}}"] & {\star}\arrow[u]\arrow[d,swap,"{g_{2r}^{-1}}"] & {\star}\arrow[l,swap,"{g_{2r}}"]\arrow[u]\arrow[d]\\
    {\star}\arrow[r,"{g_{2r-1}^{-1}}"] & {\star} & {\star}\arrow[l]\\
    {\star}\arrow[u,"{g_{2r-2}}"]\arrow[d] & {\star}\arrow[u,"{g_{2r-1}^{-1}}"]\arrow[d] & {\star}\arrow[u,"{g_{2r}}"]\arrow[d]\\
    {\vdots} & {\vdots} & {\vdots}\\
    {\star}\arrow[u]\arrow[d,swap,"{g_3}"]\arrow[r,"{g_4}"] & {\star}\arrow[u]\arrow[d,swap,"{g_4^{-1}}"] & {\star}\arrow[u]\arrow[d,"{g_5}"]\arrow[l,swap,"{g_5}"]\\
    {\star}\arrow[r,"{g_3^{-1}}"] & {\star} & {\star}\arrow[l,swap,"{g_4^{-1}}"]\\
    {\star}\arrow[u,"{g_2}"]\arrow[r,"{g_1}"]\arrow[d,swap,"{g_1}"] & {\star}\arrow[u,"{g_3^{-1}}"]\arrow[d,swap,"{g_2^{-1}}"] & {\star}\arrow[u,swap,"{g_4}"]\arrow[d,"{g_3}"]\arrow[l,swap,"{g_3}"]\\
    {\star}\arrow[r,"{g_1^{-1}}"] & {\star} & {\star}\arrow[l,swap,"{g_2^{-1}}"]\\
    {\star}\arrow[u,"{g_0}"]\arrow[r] & {\star}\arrow[u,"{g_1^{-1}g_0}"] & {\star}\arrow[u,swap,"{g_2g_1^{-1}g_0}"]\arrow[l]
\end{tikzcd}
\]
    \caption{Homotopic Paths in a Finite Group}
    \label{fig:dc}
\end{figure}
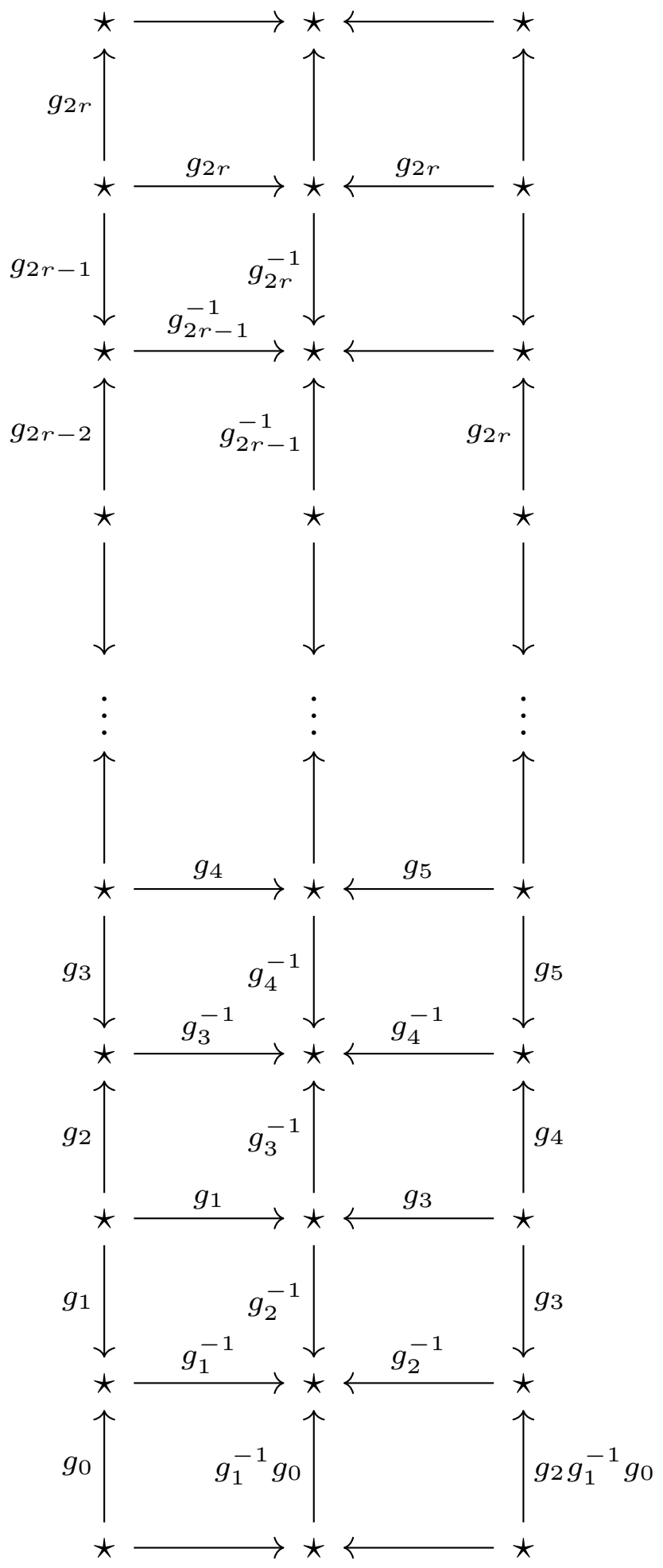

For $r\geq1$, let $g$ denote the path with the displayed
labels and let $h$ denote the path obtained by replacing
its initial three labels $g_0,g_1,g_2$ by
$g_2g_1^{-1}g_0$, shifting the remaining labels two places
to the left and filling the final positions with identities.
These paths are homotopic, as illustrated by the
commutative diagram in Figure \ref{fig:dc}.

The columns in Figure \ref{fig:dc}. are read from bottom to top, with the bottom row at path index $0$. The leftmost and rightmost columns represent $g$ and $h$, respectively. The three columns have time indices $0,1,2$, with arrows $0\to1\leftarrow2$. The displayed pattern is schematic: for a short path, use only its corresponding rows, without repeating the overlapping initial and final patterns.

All unlabeled arrows are identities. Each square commutes,
so the omitted diagonal arrows are determined by either of
the two equal composites. Extend the columns by identity
arrows on both path tails, repeat the leftmost column for
time indices at most $0$, and repeat the rightmost column
for time indices at least $2$. At each path-tail position
the horizontal arrows are identities. Thus the diagram
extends to a path homotopy with fixed tails.

Repeating this reduction gives a path homotopic to
$c^{(0)}$, where
\[
c=g_{2r}g_{2r-1}^{-1}\cdots g_2g_1^{-1}g_0.
\]
For $r=0$ the chosen representative is already $g_0^{(0)}$.
Constant paths correspond to the identity element of $G$.
Thus every path class has an induced representative.

If $g^{(0)}\sim h^{(0)}$, then
\Cref{lem:evaluation-homotopy}, applied to the identity
functor of $G$, gives $g=h$. Conversely, if $g=h$, the
induced paths coincide. Hence
\[
G\longrightarrow\kappa_1(G,\star),\qquad
g\longmapsto[g^{(0)}]
\]
is a bijection. It is a group homomorphism by
\Cref{lem:J-functor}, with the categorical composition
convention fixed above. Therefore
\[
G\cong\kappa_1(G,\star).
\]
Together with \Cref{thm:comparison}, this recovers the
isomorphism $\pi_1(BG,\star)\cong G$.

\bibliographystyle{plain}
\bibliography{refs}
\end{document}